\documentclass[12pt]{article}
\usepackage{mathrsfs}
\usepackage{amsfonts}
\usepackage{amsthm,amsmath,amssymb,anysize,longtable}
\usepackage{tikz}
\usepackage{float}
\usepackage{hyperref}
\usepackage{xcolor}
\usepackage{textcomp}
\usepackage{makecell}
\usepackage{longtable}
\usepackage{array}
\usepackage{caption}
\usepackage{float}
\usepackage{booktabs}
\usepackage{enumitem}

\newtheorem{theorem}{Theorem}
\newtheorem{lemma}[theorem]{Lemma}

\newtheorem{corollary}[theorem]{Corollary}
\usepackage{xcolor}

\usepackage[numbers,sort&compress]{natbib}
\usepackage{amsmath}
\allowdisplaybreaks[3]
\marginsize{4.2cm}{4.2cm}{3.6cm}{3cm}
\numberwithin{equation}{section}

\author{\textsc{Baojin Zhang and Liming Tang\footnote{corresponding author}}\\
\small{School of Mathematical Sciences}\\
\small{Harbin Normal University}\\
\small{150025 Harbin, China}\\
\small{E-mail: limingtang@hrbnu.edu.cn}}

\date{ }
\date{ }
\usepackage[symbol]{footmisc}

\begin{document}

\thispagestyle{empty}

\noindent{\Large
Deformations and Rigidity of Nilpotent Lie Superalgebras}
 \footnote{
The work is supported by  the NSF of Hei Longjiang Province (No. LH2024A014)
}

	\bigskip
	
	 \bigskip

\begin{center}	
	{\bf
		
    Baojin Zhang\footnote{School of Mathematical Sciences, Harbin Normal University, 150025 Harbin, China; \ 2024400038@stu.hrbnu.edu.cn}
   and
Liming Tang\footnote{School of Mathematical Sciences, Harbin Normal University, 150025 Harbin, China; \ limingtang@hrbnu.edu.cn}\footnote{corresponding author}}
\end{center}

 \begin{quotation}
{\small\noindent \textbf{Abstract}:
In this paper, we study deformations and rigidity of finite dimensional nilpotent Lie superalgebras over an algebraically closed field of characteristic zero.
We give some sufficient conditions for a nilpotent Lie superalgebra to be non-rigid  and use them to prove that certain Heisenberg Lie superalgebras and model
filiform Lie superalgebras are non-rigid.
Next, we prove that for a scheme $X$ of Lie superalgebra structures,
the orbit of a Lie superalgebra is an open subscheme of $X$ if and only if
its second cohomology relative to $X$ vanishes. 
Furthermore, we prove that every free $k$-step nilpotent Lie superalgebra is $k$-rigid, 
but there exist some free $k$-step nilpotent Lie superalgebras that are not $(k+1)$-rigid.

\medskip
 \vspace{0.05cm} \noindent{\textbf{Keywords}}:
Lie superalgebras; deformations; rigidity; $k$-rigidity.

\medskip

\vspace{0.05cm} \noindent \textbf{Mathematics Subject Classification
2020}: 14A15, 17B01, 17B30}
\end{quotation}
 \medskip

\tableofcontents
\section{Introduction}\ \ \

Deformation theory is an important tool in the study and classification of algebras.
Its foundations lie in the work of M. Gerstenhaber on associative rings \cite{MG1,MG2,MG3,MG4,MG5},
A. Nijenhuis and R. Richardson on Lie algebras \cite{ANRR2,ANRR1},
B. Binegar on Lie superalgebras \cite{BB}.
Deformation methods have also been applied to infinite dimensional Lie algebras \cite{Fialowski1,Fialowski2,Schlichenmaier,UR},
Lie algebras and Lie superalgebras in positive characteristic \cite{S. Bouarroudj,QEAM1},
and other algebraic structures \cite{BKN,T. Creutzig,QEAM2,I. Ermeidis,D. Huang,MSLY,J. Jiang,S. Liu,SY}.

In nilpotent Lie superalgebras, deformations can be used to connect different algebras.
M. Gilg studied deformations of the model filiform Lie superalgebra \cite{M.Gilg}.
Y. Khakimdjanov and R. M. Navarro showed that every filiform Lie superalgebra can be obtained
as a deformation of a model filiform Lie superalgebra \cite{KYNRM}.
M. A. Alvarez and I. Hern\'andez proved that a complex nilpotent Lie superalgebra with even and odd parts of dimension two is rigid \cite{BTS1}.
M. A. Alvarez and Y. Anza studied rigidity of two-step nilpotent Lie superalgebras \cite{Alvarez}.

Throughout this paper, the ground field $\mathbb{F}$ is algebraically closed of characteristic zero.
All Lie superalgebras are finite dimensional except for the free Lie superalgebras used in Section \ref{freealgebra}
In this setting, formal rigidity and geometric rigidity of Lie superalgebras are equivalent, and we refer to both as rigidity \cite{BTS1,BB,Roger}.
Let $L$ be a nilpotent Lie superalgebra of class at most $k$.
Fix the dimensions of its even and odd parts, and consider its orbit under changes of basis that preserve the grading~\cite{HR,HJE}.
Then $L$ is rigid if its orbit is Zariski open in the variety of all Lie superalgebra structures with these dimensions.
We call $L$ \emph{$k$-rigid} if the same orbit is open in the subvariety of nilpotent Lie superalgebra structures of class at most $k$.
Thus rigidity implies $k$-rigidity, but the converse need not hold.

For Lie algebras, the vanishing of the second adjoint cohomology group implies rigidity \cite{BTS}.
For Lie superalgebras, the corresponding sufficient condition for rigidity is the vanishing of the even part of the second adjoint cohomology group \cite{BTS1,BB}.
Whitehead's second lemma states that if $\mathfrak{g}$ is a finite dimensional simple Lie algebra over a field of characteristic zero,
then the second cohomology $H^2(\mathfrak{g},V)=0$ for every finite dimensional $\mathfrak{g}$-module $V$ \cite{Fuks}.
Taking $V=\mathfrak{g}$ with the adjoint action shows that every simple Lie algebra is rigid.
For Lie superalgebras, Whitehead's second lemma does not hold \cite{BB,Scheunert.M}.

Following the construction of deformations of Lie algebras in \cite{41},
we give some sufficient conditions for a nilpotent Lie superalgebra to be non-rigid.
We apply these conditions to prove that certain Heisenberg Lie superalgebras and model filiform Lie superalgebras are non-rigid \cite{M.Gilg,KYNRM,LiuMei}.
We then consider a scheme $X$ of Lie superalgebra structures on a fixed superspace.
We prove that the orbit of a Lie superalgebra is an open subscheme of $X$ if and only if its second cohomology relative to $X$ vanishes.
For the scheme of all Lie superalgebra structures, this gives the cohomological criterion for rigidity used in \cite{BTS1}.
We apply this criterion to prove that every free $k$-step nilpotent Lie superalgebra is $k$-rigid. 
It is worth noting that not all free $k$-step nilpotent Lie superalgebras are $(k+1)$-rigid. 
In fact, for $k\geq 2$, we construct a nontrivial deformation to show that free $k$-step nilpotent Lie superalgebras with at least 
two even genertors and at least one odd generator are not $(k+1)$-rigid.
$(k+1)$-rigid if it has at least two even generators and at least one odd generator.

\section{Basics}\label{section2}\
In this section, we recall some concepts of cohomology and deformation theory for Lie superalgebras~\cite{BB}.
Throughout, we assume the ground field $\mathbb{F}$ is algebraically closed and of characteristic $0$.

$\mathbb{Z}_{2}= \{\overline{0},\overline{1}\}$ is the additive group of integers modulo $2$;
$\mathbb{N}$ denotes the set of positive integers.
Recall that a superspace is a $\mathbb{Z}_{2}$-graded vector space.
Given a superspace $V=V_{\overline{0}}\oplus V_{\overline{1}}$ and
a homogeneous vector $v\in V_{i}$ for some $i\in \mathbb{Z}_{2}$,
we write $|v|=i$ and call $i$ the degree of $v$. For $x\in V$, we write $x=x_{\overline{0}}+x_{\overline{1}}$ for the parity decompositions of $x$.
Elements of $V_{\overline{0}}$ (resp. $V_{\overline{1}}$) are called even (resp. odd).
For two vector spaces $V$ and $V'$,
we denote by $\operatorname{Hom}_{\mathbb{F}}(V,V^{'})$ the set of all linear maps from $V$ to $V'$.
If $V$ and $V^{'}$ are superspaces,
then $\operatorname{Hom}_{\mathbb{F}}(V,V^{'})$ admits a natural $\mathbb{Z}_{2}$-grading.
For $r\in \mathbb{Z}_{2}$, we set
$$
\operatorname{Hom}_{\mathbb{F}}(V,V^{'})_{r}=\{f\in\operatorname{Hom}_{\mathbb{F}}(V,V^{'})|f(V_{s})\subseteq V_{s+r}^{'}\ \mathrm{for}\ \mathrm{all}\ s\in \mathbb{Z}_{2}\}.
$$
A map $f\in \operatorname{Hom}_{\mathbb{F}}(V,V^{'})_{r}$ is said to be homogeneous of degree $r$, and we write $|f|=r$.
Let $\mathrm{id}_{V}$ denote the identity map of $V$.
For a subset $S$ of $V$, write $\mathrm{span}_{\mathbb{F}}S$ for the linear span of $S$.

Let $V$ be a superspace.
For $p\in \mathbb{N}$, the $p$-th super exterior power of $V$, denoted by $\bigwedge^{p}_{s} V$,
is the quotient of the $p$-fold tensor product of $V$
modulo the subspace generated by elements of the form
$$
x_1 \otimes \cdots \otimes x_k \otimes x_{k+1} \otimes \cdots \otimes x_p + (-1)^{|x_{k}| |x_{k+1}|} x_1 \otimes \cdots \otimes x_{k+1} \otimes x_k \otimes \cdots \otimes x_p,\  k=1,\ldots,p-1,
$$
where $x_{i}\in V_{\overline{0}}\cup V_{\overline{1}}$, $i=1,\ldots,p$.
We denote the equivalence class of $x_1\otimes\cdots\otimes x_p$ in ${\bigwedge}^{p}_{s} V$ by
$x_1 \wedge \cdots \wedge x_p$.
The space $\bigwedge^{p}_{s} V$ is a superspace with grading $|x_1 \wedge \cdots \wedge x_p|=|x_{1}|+\ldots+|x_{p}|$. 
For $i,j\in \mathbb{N}$,
let $\varphi \in \operatorname{Hom}_{\mathbb{F}}( V^{\otimes^{i}}, V)$
and $\psi \in \operatorname{Hom}_{\mathbb{F}}( V^{\otimes^{j}}, V)$,
and define $\varphi \circ \psi$ by
\[
\varphi \circ \psi(x_1,\dots, x_{i+j-1}) = \varphi(\psi(x_1, \dots, x_j), x_{j+1}, \dots, x_{i+j-1}),\ x_1, \dots, x_{i+j-1}\in V.
\]
For $\varphi \in \operatorname{Hom}_{\mathbb{F}}(V^{\otimes^{i}}, V)$, we define its powers inductively by
\[
 \varphi^0 = \mathrm{id}_{V},\  \varphi^k = \varphi \circ \varphi^{k-1},\  k\in \mathbb{N}.
\]
For $\varphi\in \operatorname{Hom}_{\mathbb{F}}(V^{\otimes^{3}},V)$ and homogeneous elements $ x,y,z\in V$, we define the cyclic sum
\[
\sum_{\mathrm{cyc}} (-1)^{\xi_{x,y,z}}\varphi(x, y, z) = (-1)^{|x||z|}\varphi(x, y, z) + (-1)^{|y||x|}\varphi(y, z, x) + (-1)^{|z||y|}\varphi(z, x, y).
\]
In particular, for $\mu \in \operatorname{Hom}_{\mathbb{F}}( \bigwedge^{2}_{s} V, V)$ and  homogeneous elements $x,y,z\in V$,
the equation $\sum_{\mathrm{cyc}} (-1)^{\xi_{x,y,z}}\mu \circ \mu(x, y, z) = 0$ is called the \emph{super Jacobi identity}.
For subspaces $U$, $W$ of $V$, the subspace spanned by all products is denoted by
\[
\mu(U,W) = \mathrm{span}_{\mathbb{F}}\{\mu(x,y) \mid x\in U,y \in W\}.
\]
A Lie superalgebra $(\mathfrak{g},\mu)$ is a superalgebra whose product $\mu\in \operatorname{Hom}_{\mathbb{F}}( \bigwedge^{2}_{s}\mathfrak{g},\mathfrak{g})_{\overline{0}}$
satisfies the super Jacobi identity. The map $\mu$ is called the \emph{Lie super product} of $\mathfrak{g}$.
For a Lie superalgebra $(\mathfrak{g},\mu)$, we define the lower central series
$$
\begin{cases}
\mathfrak{g}^{1}=\mathfrak{g},\\
\mathfrak{g}^{i+1}=\mu(\mathfrak{g},\mathfrak{g}^{i}),\ i\in \mathbb{N}.
\end{cases}
$$
If there exists an integer $q$ such that $\mathfrak{g}^{q}=\{0\}$, then $(\mathfrak{g},\mu)$ is called a \emph{nilpotent Lie superalgebra}.

Let $(\mathfrak{g},\mu)$ be a Lie superalgebra. Define
$d^p : \operatorname{Hom}_{\mathbb{F}}( \bigwedge^{p}_{s}\mathfrak{g}, \mathfrak{g}) \to \operatorname{Hom}_{\mathbb{F}}( \bigwedge^{p+1}_{s}\mathfrak{g}, \mathfrak{g})$ as follows. For a homogeneous element
$\phi \in \operatorname{Hom}_{\mathbb{F}}( \bigwedge^{p}_{s}\mathfrak{g}, \mathfrak{g})$ and homogeneous elements $x_{1},\ldots,x_{p+1}\in \mathfrak{g}$,
\begin{align*}
&d^p(\phi)(x_1 \wedge \cdots \wedge x_{p+1})\\
&= \sum_{1 \leq i < j \leq p+1} (-1)^{\sigma_{i,j}(x_1,\dots,x_{p+1})} \phi(\mu(x_i, x_j) \wedge x_1 \wedge \cdots \wedge \hat{x}_i \wedge \cdots \wedge \hat{x}_j \wedge \cdots \wedge x_{p+1}) \\
&\quad + \sum_{1 \leq i\leq p+1} (-1)^{\gamma_i(x_1,\dots,x_{p+1},\phi)} \mu(x_i, \phi(x_1 \wedge \cdots \wedge \hat{x}_i \wedge \cdots \wedge x_{p+1})),
\end{align*}
where $\hat{x}_i$ means that the factor $x_{i}$ is omitted from the wedge product, and
\[
\sigma_{i,j}(x_1, \dots, x_{p+1}) = i + j + |x_{i}|(|x_{1}| + \cdots + |x_{i-1}|) + |x_{j}|(|x_{1}| + \cdots + |x_{j-1}| + |x_{i}|),
\]
\[
\gamma_i(x_1, \dots, x_{p+1}, \phi) = i + 1 + |x_{i}|(|x_{1}| + \cdots + |x_{i-1}| + |\phi|).
\]
For $p\in \mathbb{N}$, let
$$Z^p(\mathfrak{g}, \mathfrak{g}) = \operatorname{Ker} d^p,\ p \ge 1,$$
$$B^p(\mathfrak{g}, \mathfrak{g}) = \operatorname{Im} d^{p-1}, \ p \ge 2.$$

Then the \emph{$p$-th cohomology} is:
\[
H^p(\mathfrak{g}, \mathfrak{g}) = Z^p(\mathfrak{g}, \mathfrak{g}) / B^p(\mathfrak{g}, \mathfrak{g}), \ p\geq 2.
\]

Let $\mathbb{F}((t))$ be the field of formal Laurent series with coefficients in $\mathbb{F}$, i.e.,
$$\mathbb{F}((t))=\{\sum_{n\in \mathbb{Z}}a_{n}t^{n}|a_{n}\in \mathbb{F}\ \mathrm{and}\ a_{n}=0\ \mathrm{for}\ n\ll 0\},$$
and set $\overline{\mathfrak{g}} = \mathfrak{g} \otimes_{\mathbb{F}}\mathbb{F}((t))$.
If $\varphi \in \operatorname{Hom}_{\mathbb{F}}( \bigwedge^{2}_{s} \mathfrak{g},\mathfrak{g})$,
then $\varphi$ extends naturally to an $\mathbb{F}((t))$-bilinear map on $\overline{\mathfrak{g}}$, denoted by $\overline{\varphi}$
and given by
\[
\overline{\varphi}(v \otimes f(t), w \otimes g(t)) = \varphi(v, w) \otimes f(t)g(t),\ v,w\in \mathfrak{g}, \ f(t),g(t)\in \mathbb{F}((t)).
\]
For an element $v \otimes f(t)\in \overline{\mathfrak{g}}$ and a series $Y(t)\in \mathbb{F}((t))$, we set
\[
Y(t)(v \otimes f(t))= v \otimes Y(t)f(t).
\]
Let $(\mathfrak{g}=\mathfrak{g}_{\overline{0}}\oplus \mathfrak{g}_{\overline{1}},\mu)$ be a Lie superalgebra.
Then $(\overline{\mathfrak{g}},\overline{\mu})$ is a Lie superalgebra.
A Lie super product $\mu_{t}$ on $\overline{\mathfrak{g}}$ is called a \emph{deformation} of $\mu$ if there exist some even maps
$\varphi_i \in \mathrm{Hom}_{F}(\bigwedge^{2}_{s}\mathfrak{g}, \mathfrak{g})$ for $i\in \mathbb{N}$ such that
\begin{align}\label{equa1}
\mu_{t} = \overline{\mu} + \sum_{i\geq1}t^{i}\overline{\varphi_{i}}.
\end{align}
The deformation $\mu_t$ is \emph{trivial} if there exists an automorphism $g$ of $\overline{\mathfrak{g}}$ of the form
\begin{align}\label{equa2}
g = \mathrm{Id} + \sum_{i\geq1}t^{i} g_{i},
\end{align}
where $\mathrm{Id}$ is the identity map on $\overline{\mathfrak{g}}$ and each
$g_i\in \operatorname{Hom}_{\mathbb{F}}( \overline{\mathfrak{g}}, \overline{\mathfrak{g}})_{\overline{0}}$, $i\in \mathbb{N}$,
such that $\mu_t(x,y) = g(\overline{\mu}(g^{-1}(x), g^{-1}(y))), \text{ for all } x,y\in \overline{\mathfrak{g}}$.
Otherwise, $\mu_t$ is called a \emph{non-trivial deformation} of $\mu$.
If $(\mathfrak{g}, \mu)$ admits no non-trivial deformation, we call it \emph{rigid}; otherwise, it is called \emph{non-rigid}.

\section{Non-rigidity of nilpotent Lie superalgebras}\label{section3}
\subsection{Sufficient conditions for non-rigidity of nilpotent Lie superalgebras}\label{section3.1}
In this section, we assume that all superspaces and superalgebras are finite-dimensional.
\begin{lemma}\label{lemma1}
Let $(\mathfrak{g},\mu)$ be a Lie superalgebra and let $\psi \in Z^2(\mathfrak{g}, \mathfrak{g})_{\overline{0}}$.
Then the following hold:
\begin{enumerate}[label=(\arabic*),font=\textnormal]
    \item for all homogeneous $x,y,z \in \mathfrak{g}$,
\begin{align}\label{equa3}
\sum_{\mathrm{cyc}} (-1)^{\xi_{x,y,z}}(\psi\circ\mu+\mu\circ\psi)(x,y,z) = 0.
\end{align}
    \item The map $\overline{\mu} + t\overline{\psi}$ is a deformation of $\mu$ if and only if $(\overline{\mathfrak{g}},\overline{\psi})$
is a Lie superalgebra.
    \item If $\overline{\mu} + t\overline{\psi}$ is a trivial deformation of $\mu$,
then the bilinear map $\overline{\psi}$ lies in $B^2(\overline{\mathfrak{g}}, \overline{\mathfrak{g}})_{\overline{0}}$.
\end{enumerate}
\end{lemma}
\begin{proof}
(1) This follows directly from the definition.

(2) Since $(\mathfrak{g},\mu)$ is a Lie superalgebra and $\psi \in Z^2(\mathfrak{g}, \mathfrak{g})_{\overline{0}}$, we have
\begin{align*}
\sum_{\mathrm{cyc}} (-1)^{\xi_{x,y,z}}\overline{\mu}^{2}(x,y,z)
=\sum_{\mathrm{cyc}} (-1)^{\xi_{x,y,z}}(\overline{\mu}\circ\overline{\psi}+\overline{\psi}\circ\overline{\mu})(x,y,z)
=0.
\end{align*}
Thus
\begin{align*}
\sum_{\mathrm{cyc}} (-1)^{\xi_{x,y,z}}(\overline{\mu} + t\overline{\psi})^{2}(x,y,z)
= t^2 \sum_{\mathrm{cyc}} (-1)^{\xi_{x,y,z}}\overline{\psi}^{2}(x,y,z).
\end{align*}
Therefore, $\overline{\mu} + t\overline{\psi}$ is a deformation of $\mu$ if and only if $(\overline{\mathfrak{g}},\overline{\psi})$
is a Lie superalgebra.


(3) If $\overline{\mu} + t\overline{\psi}$ is a trivial deformation of $\mu$,
then there exists an automorphism $g = \mathrm{Id} + \sum_{i\geq1}t^{i} g_{i}$ of $\overline{\mathfrak{g}}$
such that
$$(\overline{\mu} + t\overline{\psi})(x,y) = g(\overline{\mu}(g^{-1}(x), g^{-1}(y))), \qquad\text{for all } x,y \in \overline{\mathfrak{g}}.$$
Writing $O(t^{2})$ for terms of degree greater than one, we obtain for all $x,y \in \overline{\mathfrak{g}}$
\begin{align*}
(\overline{\mu} + t\overline{\psi})(x,y) &= g(\overline{\mu}(g^{-1}(x), g^{-1}(y))) \\
&=g(\overline{\mu}(x-tg_{1}(x)+O(t^{2}),y-tg_{1}(y)+O(t^{2})))\\
&= (\mathrm{Id}+tg_{1}+O(t^{2}))\left(\overline{\mu}(x,y) - t(\overline{\mu}(x, g_{1} (y)) + \overline{\mu}(g_1 (x), y)) + O(t^{2})\right) \\
&= \overline{\mu}(x,y) - t(\overline{\mu}(x, g_1 (y)) + \mu(g_1 (x), y) - g_1\overline{\mu}(x,y)) + O(t^{2}).
\end{align*}
Comparing the coefficients of \(t\) gives
$$ \overline{\psi}(x,y)=g_1(\overline{\mu}(x,y))-\overline{\mu}(x, g_1 (y)) - \overline{\mu}(g_1 (x), y),\qquad\text{for all } x,y \in \overline{\mathfrak{g}}.$$
Hence $\overline{\psi} \in B^2(\overline{\mathfrak{g}}, \overline{\mathfrak{g}})_{\overline{0}}$.
\end{proof}

We introduce the following notation: let $(\mathfrak{g},\mu)$ be a Lie superalgebra.
For $\psi \in \operatorname{Hom}_{\mathbb{F}}( \bigwedge^{2}_{s} \mathfrak{g},\mathfrak{g})$
and $x \in \mathfrak{g}$, denote by $\psi_x$ the map given by
$$\psi_x(v) = \psi(x, v),\ \mathrm{for }\ v\in \mathfrak{g}.$$
Let $I$ be a $\mathbb{Z}_{2}$-graded subspace of $\mathfrak{g}$.
If for every $x\in \mathfrak{g}$ and $y\in I$, one has $\mu(x,y)\in I$, then $I$ is called an \emph{ideal} of $\mathfrak{g}$.

\begin{theorem}\label{theoremmm2}
Let $(\mathfrak{g},\mu)$ be a nilpotent Lie superalgebra and let $K$ be an ideal of $(\mathfrak{g},\mu)$ such that
$\mathfrak{g} = K \oplus \mathbb{F}\omega$ for a non-zero element $\omega \in \mathfrak{g}_{\bar{0}}$.
If there exists a map $\varphi\in Z^1(K, K)_{\overline{0}}$ that has a non-zero eigenvalue,
then $(\mathfrak{g},\mu)$ is non-rigid.
\end{theorem}
\begin{proof}
 Let $\varphi \in Z^1(K, K)_{\overline{0}}$ have a non-zero eigenvalue.
Define $\varphi' \in \operatorname{Hom}_{\mathbb{F}}( \bigwedge^{2}_{s} \mathfrak{g}, \mathfrak{g})$ by
\begin{align*}
&\varphi'(\omega, k) = -\varphi'(k, \omega)= \varphi(k) \\
&\varphi'(k_{1}, k_{2}) = \varphi'(\omega, \omega)=0 \quad \text{for all } k, k_{1}, k_{2} \in K.
\end{align*}
Next, we verify $\overline{\mu} + t\overline{\varphi'}$ is a deformation of $\mu$.
We need to prove $(\mathfrak{g},\varphi')$ is a Lie superalgebra and $\varphi'\in Z^2(\mathfrak{g}, \mathfrak{g})$.
From the definition of $\varphi'$,
one checks directly that for all homogeneous elements $x, y, z \in \mathfrak{g}$,
\[
\sum_{\mathrm{cyc}} (-1)^{\xi_{x,y,z}}\varphi'(\varphi'(x, y), z)=0.
\]
Hence $(\mathfrak{g},\varphi')$ is a Lie superalgebra.
Because $K$ is an ideal and $\varphi'(k_{1}, k_{2}) = \varphi'(\omega, \omega) = 0$, for all $k_{1}, k_{2}\in K$, it follows that,
for all homogeneous elements $x, y,z \in \mathfrak{g}$,
\begin{align*}
&\sum_{\mathrm{cyc}} (-1)^{\xi_{x,y,z}}\mu(\varphi'(x, y), z) + \sum_{\mathrm{cyc}} (-1)^{\xi_{x,y,z}}\varphi'(\mu(x, y), z)=0.
\end{align*}
Hence $\varphi'\in Z^2(\mathfrak{g}, \mathfrak{g})$,
and therefore $\overline{\mu} + t\overline{\varphi'}$ is a deformation of $\mu$.

From the definition, $\varphi'_\omega|_{K} = \varphi$. Hence any eigenvalue of $\varphi$ in $K$ is also an eigenvalue of $\varphi'_\omega$,
and because $\varphi$ has a non-zero eigenvalue, $\varphi'_\omega$ is not nilpotent. Consequently, the Lie superalgebra $(\mathfrak{g}, \varphi')$ is not nilpotent.
Next, we prove that $\overline{\mu} + t\bar{\varphi'}$ is a non-trivial deformation of $\mu$.
Suppose that $\overline{\mu} + t\bar{\varphi'}$ is a trivial deformation. There exists an automorphism
$g = \mathrm{Id} + \sum_{i\geq1}t^{i} g_{i}$ of $\overline{\mathfrak{g}}$ such that
$$(\overline{\mu}+t\bar{\varphi'})^{k}(x_{1},\ldots,x_{k+1})=g\overline{\mu}^{k}(g^{-1}(x_{1}),\ldots,g^{-1}(x_{k+1})).$$
It follows that $(\overline{\mathfrak{g}},\overline{\mu} + t\bar{\varphi'})$ is a nilpotent Lie superalgebra.
Hence there exists $q\in \mathbb{N}$ such that $(\overline{\mu}+t\bar{\varphi'})^{q}=0$.
Because the highest order term of $(\overline{\mu} + t\bar{\varphi'})^{q}$ is $t^q \bar{\varphi'}^q$,
it follows that $(\overline{\mathfrak{g}}, \bar{\varphi'})$ is a nilpotent Lie superalgebra. This is a contradiction.
Therefore, the deformation $\overline{\mu} + t\bar{\varphi'}$ is non-trivial, equivalently, $(\mathfrak{g},\mu)$ is non-rigid.
\end{proof}

We write $C(\mathfrak{g})$ for the center of a Lie superalgebra $(\mathfrak{g},\mu)$.
\begin{corollary}\label{proposition7}
Let $(\mathfrak{g},\mu)$ be a nilpotent Lie superalgebra and let $K$ be an ideal of $(\mathfrak{g},\mu)$ such that
$\mathfrak{g} = K \oplus \mathbb{F}\omega$ for a non-zero element $\omega \in \mathfrak{g}_{\bar{0}}$.
If $C(K)$ is not contained in $\mu(K,K)$, then $(\mathfrak{g},\mu)$ is non-rigid. 
\end{corollary}
\begin{proof}
Fix a non-zero homogeneous element $k \in C(K)\setminus \mu(K,K)$. Choose an even linear map $\varphi: K \to C(K)$ such that
\[
\varphi(k) = k, \qquad
\varphi(\mu(x,y))=0, \;\; x,y\in K.
\]
Clearly, $\varphi\in Z^1(K, K)_{\overline{0}}$ and $\varphi$ has the eigenvalue $1$.
By Theorem~\ref{theoremmm2}, $\mu$ admits a non-trivial deformation, equivalently, $(\mathfrak{g},\mu)$ is non-rigid.
\end{proof}

Let $(\mathfrak{g},\mu)$ be a Lie superalgebra and $(\mathfrak{h},\mu)$ be a subalgebra of $(\mathfrak{g},\mu)$.
For $x \in \mathfrak{g}$, let $\mathrm{ad}_x : \mathfrak{g} \to \mathfrak{g}$ be the adjoint map.
For $h \in \mathfrak{h}$, we write $\mathrm{ad}^{\mathfrak{h}}_{h}$
for the restriction of $\mathrm{ad}_h$ to $\mathfrak{h}$.

\begin{corollary}
Let $(\mathfrak{g},\mu)$ be a 2-step nilpotent Lie superalgebra and let $K$ be a non-zero ideal of $(\mathfrak{g},\mu)$ such that
$\mathfrak{g} = K \oplus \mathbb{F}\omega$ for a non-zero element $\omega \in \mathfrak{g}_{\bar{0}}$.
Then $(\mathfrak{g},\mu)$ is non-rigid.   
\end{corollary}
\begin{proof}
Choose a superspace $W$ such that $K = \mu(\mathfrak{g},\mathfrak{g}) \oplus W$, and define an even linear map $\varphi:K\rightarrow K$ as follows:
\begin{align*}
&\varphi(v) = 2v,\ v\in \mu(\mathfrak{g},\mathfrak{g}), \\
&\varphi(x) = x,\ x \in W.
\end{align*}
One checks directly that $\varphi\in Z^1(K, K)_{\overline{0}}$.
Hence, by Theorem~\ref{theoremmm2},
$\mu$ admits a non-trivial deformation, equivalently, $(\mathfrak{g},\mu)$ is non-rigid.
\end{proof}

We next illustrate Theorem \ref{theoremmm2} with Heisenberg Lie superalgebras \cite{LiuMei} and model filiform Lie superalgebras \cite{M.Gilg}.

\subsection{Non-rigidity of Heisenberg Lie superalgebras}\label{section3.2}
A Lie superalgebra $\mathfrak{g} = \mathfrak{g}_{\bar 0} \oplus \mathfrak{g}_{\bar 1}$
is called a \emph{Heisenberg Lie superalgebra} if $\mu(\mathfrak{g}, \mathfrak{g}) = C(\mathfrak{g})$ and $\dim C(\mathfrak{g}) = 1$,
where $C(\mathfrak{g})$ denotes the center of $\mathfrak{g}$.
Heisenberg Lie superalgebras $\mathfrak{g}$ fall into the following two classes.
\begin{enumerate}[label=(\arabic*),font=\textnormal]
\item \textbf{Even-center type:}
A homogeneous basis is given by
\[
\{u_1,\dots,u_r, v_1,\dots,v_r, z \mid w_1,\dots,w_s\},
\]
where $r,s \ge 0$ and $r+s\ge 1$, the elements before the bar are even, and those after the bar are odd.
The non-zero Lie super products of $\mu$ are
\[
\mu(u_i, v_i) = z = \mu(w_j, w_j), \qquad i=1,\dots,r,\; j=1,\dots,s.
\]
\item \textbf{Odd-center type:}
A homogeneous basis is given by
\[
\{v_1,\dots,v_r \mid z, w_1,\dots,w_r\},
\]
where $r \ge 1$ is an integer, the elements before the bar are even, those after the bar are odd.
The non-zero Lie super products of $\mu$ are
\[
\mu(v_i, w_i) = z, \qquad i=1,\dots,r.
\]
\end{enumerate}
The dimension of a Lie superalgebra $\mathfrak{g}=\mathfrak{g}_{\overline{0}}\oplus\mathfrak{g}_{\overline{1}}$ is denoted by $(n|m)$,
where $n = \dim \mathfrak{g}_{\overline{0}}$ and $m = \dim \mathfrak{g}_{\overline{1}}$.
\begin{theorem}\label{Heisen}
Let $(\mathfrak{g},\mu)$ be an $(n|m)$-dimensional Heisenberg Lie superalgebra.
\begin{enumerate}[label=(\arabic*),font=\textnormal]
\item If $(\mathfrak{g},\mu)$ is of even-center type and $n > 1$, then $(\mathfrak{g},\mu)$ is non-rigid. 
\item If $(\mathfrak{g},\mu)$ is of odd-center type and $n > 0$, then $(\mathfrak{g},\mu)$ is non-rigid. 
\end{enumerate}
\end{theorem}
\begin{proof}
(1) Let
\[
\{u_1,\dots,u_r, v_1,\dots,v_r, z \mid w_1,\dots,w_s\}
\]
be a homogeneous basis of $\mathfrak{g}$, where $r \ge 1$ and $s \ge 0$. Here $u_1,\dots,u_r, v_1,\dots,v_r, z$ are even and $w_1,\dots,w_s$ are odd.
Define $K$ to be the superspace spanned by
\[
\{u_2,\dots,u_r, v_1,\dots,v_r, z\mid w_1,\dots,w_s\}.
\]
Clearly, $K$ is an ideal of $\mathfrak{g}$, and $\mathfrak{g} = K \oplus \mathbb{F}u_1$.

Define a linear map $D \colon K \to K$ by prescribing its values on the basis as follows:
\[
\begin{aligned}
D(z) &= 2z, \\
D(v_i) &= v_i \quad (1\le i\le r), \\
D(u_i) &= u_i \quad (2\le i\le r), \\
D(w_j) &= w_j \quad (1\le j\le s).
\end{aligned}
\]
Clearly,  $D \in Z^1(K,K)_{\overline{0}}$
and $D$ has non-zero eigenvalues. By Theorem \ref{theoremmm2}, $(\mathfrak{g},\mu)$ is non-rigid.

(2)
Let
\[
\{v_1,\dots,v_r \mid z, w_1,\dots,w_r\}
\]
 be a homogeneous basis of $\mathfrak{g}$,
where $r \ge 1$. Here $v_1,\dots,v_r$ are even and $z, w_1,\dots,w_r$ are odd.
Define $K$ to be the superspace spanned by
\[
\{v_2,\dots,v_r, z, w_1,\dots,w_r\}.
\]
Clearly, $K$ is an ideal of $\mathfrak{g}$ and $\mathfrak{g} = K \oplus \mathbb{F}v_1$.

Define a linear map $D \colon K \to K$ by
\[
\begin{aligned}
D(z) &= 2z, \\
D(v_i) &= v_i \quad (2\le i\le r), \\
D(w_i) &= w_i \quad (1\le i\le r).
\end{aligned}
\]
Therefore $D \in Z^1(K,K)_{\overline{0}}$, and $D$ has a non-zero eigenvalue. By Theorem \ref{theoremmm2}, $(\mathfrak{g},\mu)$ is non-rigid.
\end{proof}


\subsection{Non-rigidity of model filiform Lie superalgebras}\label{section3.3}
Let $(\mathfrak{g}, \mu)$ be a nilpotent Lie superalgebra with $\mathfrak{g}_{\overline{0}}\neq 0$ and $\mathfrak{g}_{\overline{1}}\neq 0$.
Define
$$
\mathfrak{g}_{\overline{0}}^{1}=\mathfrak{g}_{\overline{0}}, \ \ \mathfrak{g}_{\overline{0}}^{i+1}=
\mu(\mathfrak{g}_{\overline{0}},\mathfrak{g}_{\overline{0}}^{i}),\ i\in \mathbb{N}
$$
and
$$
\mathfrak{g}_{\overline{1}}^{1}=\mathfrak{g}_{\overline{1}}, \ \ \mathfrak{g}_{\overline{1}}^{i+1}=
\mu(\mathfrak{g}_{\overline{0}},\mathfrak{g}_{\overline{1}}^{i}),\ i\in \mathbb{N}.
$$
Let $\mathfrak{g}$ be a nilpotent Lie superalgebra.
The \emph{super-nilindex} of $\mathfrak{g}$ is the pair $(p,q)$ defined by $\mathfrak{g}_{\overline{0}}^{p}=\{0\}$, $\mathfrak{g}_{\overline{0}}^{p-1}\neq \{0\}$
and $\mathfrak{g}_{\overline{1}}^{q}=\{0\}$, $\mathfrak{g}_{\overline{1}}^{q-1}\neq \{0\}$.
Let $(\mathfrak{g}=\mathfrak{g}_{\overline{0}}\oplus \mathfrak{g}_{\overline{1}},\mu)$ be a nilpotent Lie superalgebra with $\mathrm{dim} \mathfrak{g}_{\overline{0}}=n+1$
and $\mathrm{dim} \mathfrak{g}_{\overline{1}}=m$. $(\mathfrak{g},\mu)$ is called a \emph{filiform Lie superalgebra} \cite{M.Gilg} if its super-nilindex is $(n+1,m+1)$.

Let $n,m\in \mathbb{N}$. A filiform Lie superalgebra $(\mathfrak{g} = \mathfrak{g}_{\bar 0} \oplus \mathfrak{g}_{\bar 1}, \mu)$
with $\dim \mathfrak{g}_{\bar 0} = n+1$ and $\dim \mathfrak{g}_{\bar 1} = m$ is called the \emph{model filiform Lie superalgebra}
 if there exists a homogeneous basis
\[
\{X_0, X_1, \dots, X_n|Y_1, \dots, Y_m\},
\]
such that the non-zero Lie super products are given by
\[
\mu(X_0, X_i) = X_{i+1}, \quad 1 \le i \le n-1,\qquad
\mu(X_0, Y_j) = Y_{j+1}, \quad 1 \le j \le m-1.
\]
\begin{theorem}\label{modelfili}
The $(n+1\mid m)$-dimensional model filiform Lie superalgebra $(\mathfrak{g},\mu)$ with $n \ge 1$ and $m \ge 1$ is non-rigid. 
\end{theorem}

\begin{proof}
Suppose $\{X_0,X_1,\dots,X_n | Y_1,\dots,Y_m\}$
is a homogeneous basis of $\mathfrak{g}$, where the elements before the bar are even, and those after the bar are odd. The non-zero Lie super products are
\[
\begin{aligned}
\mu(X_0,X_i)&=X_{i+1},\quad 1\le i\le n-1,\\
\mu(X_0,Y_j)&=Y_{j+1},\quad1\le j\le m-1.
\end{aligned}
\]
Set $K=\operatorname{span}\{X_1,\dots,X_n|Y_1,\dots,Y_m\}$. It is clear that $K$ is an ideal of $\mathfrak{g}$ and
\[
\mathfrak{g}=K\oplus\mathbb{F}X_0.
\]
Define a linear map $D\colon\mathfrak{g}\to\mathfrak{g}$ by
\[
\begin{aligned}
D(X_0)&=X_0,\\
D(X_i)&=(i+1)X_i,\;\;1\le i\le n,\\
D(Y_j)&=(j+1)Y_j,\;\;1\le j\le m.
\end{aligned}
\]
Then $D|_{K}\in Z^1(K, K)_{\overline{0}}$, and
all eigenvalues of $D|_{K}$ are non-zero.
Theorem~\ref{theoremmm2} implies that $(\mathfrak{g},\mu)$ is non-rigid.
\end{proof}


\section{Schemes and rigidity of  Lie superalgebras}\label{section4}
In this section, we establish a criterion for the rigidity of Lie superalgebras from a geometric viewpoint.
\subsection{The schemes of  Lie superalgebras}
First, we recall some basic facts about schemes. For a more systematic treatment of scheme theory, see References \cite{HR,HJE}.

Fix $n,m\in \mathbb{N}$. Let $\mathbb{A}^{N}_{\mathbb{F}}$ be the affine $N$-dimensional space over $\mathbb{F}$, where
\[
N = \frac{n^{3}-n^{2}+3nm^{2}+nm}{2},
\]
and let $X \subset \mathbb{A}^{N}_{\mathbb{F}}$ be a closed subscheme.
Let $\epsilon$ be a dual number, i.e. an element satisfying $\epsilon^{2}=0$,
and set $\mathbb{F}[\epsilon] = \{ a + b\epsilon \mid a,b \in \mathbb{F}\}$.
We denote by $X(\mathbb{F})$ (resp.\ $X(\mathbb{F}[\epsilon])$) the set of $\mathbb{F}$-rational
(resp.\ $\mathbb{F}[\epsilon]$-rational) points of $X$.
For $x \in X(\mathbb{F})$, the Zariski tangent space $T_{x}X$ of $X$ at $x$ can be computed as
\[
T_{x}X = \{\, y \in \mathbb{F}^{N} | x + \epsilon y \in X(\mathbb{F}[\epsilon]) \,\}.
\]
We have $\dim_{x} X \leq \dim T_{x}X$,
where $\dim_{x} X$ is the dimension of the local ring of $X$ at $x$ and $\dim T_{x}X$ is
the dimension of $T_{x}X$ as a vector space over $\mathbb{F}$.
The equality holds if and only if $x$ is a non-singular point of $X$.

We think of $\mathbb{A}^{N}_{\mathbb{F}}$ as representing the functor $\mathcal{B}$:
for a commutative $\mathbb{F}$-algebra $R$, let $V=R^n \oplus R^m$, where elements of $R^n$ have degree $0$ and elements of $R^m$ have degree $1$. Then
\[
\mathcal{B}(R) = \operatorname{Hom}_{R}(\bigwedge^{2}_{s} V, V)_{\overline{0}}.
\]
For any $n\in \mathbb{N}$, let $\mathrm{GL}_n$ be the general linear group scheme of degree $n$,
$\mathfrak{gl}_n$ be the tangent space of $\mathrm{GL}_n$ at the identity,
and for a commutative $\mathbb{F}$-algebra $R$, let $\mathrm{GL}_{n}(R)$ denote
the group of invertible $n\times n$ matrices with entries in $R$.
The action of the linear group $\mathrm{GL}_n \times \mathrm{GL}_m$ on $\mathbb{A}^{N}_{\mathbb{F}}$ is defined as follows.
For $(g,h) \in \mathrm{GL}_n(R) \times \mathrm{GL}_m(R)$ and $\mu \in \mathcal{B}(R)$,
\[
\big( (g, h) \cdot \mu \big)( (x+u), (y+v) )
= (g,h) \Big( \mu\big( (g^{-1}(x)+h^{-1}(u)),\, (g^{-1}(y)+h^{-1}(v)) \big) \Big), x,y\in R^{n}, u,v\in R^{m}.
\]
One checks that $(g,h)\cdot\mu\in \mathcal{B}(R)$,
so the action is well defined on $\mathbb{A}^{N}_{\mathbb{F}}$.

Let $X \subset \mathbb{A}_{\mathbb{F}}^{N}$ be a closed subscheme that
is invariant under the action of $\mathrm{GL}_n \times \mathrm{GL}_m$.
Recall that a subscheme is called \emph{reduced} if its structure sheaf has no non-zero nilpotent elements.
Fix $\mu \in X(\mathbb{F})$.
The image of the orbit map $\mathrm{GL}_n \times \mathrm{GL}_m \to X$, $(g, h) \mapsto (g, h) \cdot \mu$, is locally closed in $X$.
The orbit $O(\mu)$ of $\mu$ is this image, viewed as a reduced subscheme of $X$.
It is smooth over $\mathbb{F}$.
The isotropy group $G_\mu$ at $\mu$ is a closed subgroup of $\mathrm{GL}_n \times \mathrm{GL}_m$,
and for all commutative $\mathbb{F}$-algebras $R$,
\[
G_\mu(R) = \{ (g, h) \in \mathrm{GL}_n(R) \times \mathrm{GL}_m(R) | (g, h) \cdot \mu_R = \mu_R \},
\]
where $\mu_R \in X(R)$ denotes the image of $\mu \in X(\mathbb{F})$ in $X(R)$. The orbit map
\[
\mathrm{GL}_n \times \mathrm{GL}_m \to O(\mu)
\]
induces an $\mathbb{F}$-isomorphism
\[
(\mathrm{GL}_n \times \mathrm{GL}_m)/G_\mu \cong O(\mu).
\]
For $\mu \in X(\mathbb{F})$, we define
\[
Z_X^2(\mu, \mu) = T_\mu(X) = \{ \omega : ( \mathbb{F}^n \oplus \mathbb{F}^m )\times( \mathbb{F}^n \oplus \mathbb{F}^m ) \to \mathbb{F}^n \oplus \mathbb{F}^m \mid \mu + \epsilon \omega \in X(\mathbb{F}[\epsilon]) \},
\]
and the subspace
\[
B^2(\mu, \mu) = \{ \delta(g, h) : ( \mathbb{F}^n \oplus \mathbb{F}^m )\times( \mathbb{F}^n \oplus \mathbb{F}^m ) \to \mathbb{F}^n \oplus \mathbb{F}^m \mid (g, h) \in \mathfrak{gl}_n(\mathbb{F}) \oplus \mathfrak{gl}_m(\mathbb{F}) \},
\]
where $\delta(g, h)$ is the $\mathbb{F}$-bilinear map defined by
\[
\delta(g, h)(z, w) = (g, h)\big( \mu(z, w) \big) - \mu\big( (g, h)z, w \big) - \mu\big( z, (g, h)w \big), z,w\in \mathbb{F}^{n}\oplus \mathbb{F}^{m}.
\]
Notice that
\[
B^2(\mu, \mu) \subseteq Z_X^2(\mu, \mu).
\]
Given $(g, h) \in \mathfrak{gl}_n(\mathbb{F}) \oplus \mathfrak{gl}_m(\mathbb{F})$, we have
\[
(I + \epsilon g, I + \epsilon h) \in \mathrm{GL}_n(\mathbb{F}[\epsilon]) \times \mathrm{GL}_m(\mathbb{F}[\epsilon]),
\]
and it is easy to check that
\begin{equation}\label{12}
\mu + \epsilon\, \delta(g, h) = (I + \epsilon g, I + \epsilon h) \cdot \mu_{\mathbb{F}[\epsilon]} \in X(\mathbb{F}[\epsilon]),
\end{equation}
which shows that $\delta(g, h) \in Z_X^2(\mu, \mu)$.
Finally, set
\[
H_X^2(\mu, \mu) = \frac{Z_X^2(\mu, \mu)}{B^2(\mu, \mu)}.
\]

\begin{theorem}\label{rigid-cohom}
Let $\mu \in X(\mathbb{F})$. $O(\mu)$ is an open subscheme of $X$ if and only if $H_X^2(\mu, \mu) = 0$.
\end{theorem}
\begin{proof}
We first prove that $T_\mu O(\mu)$ is isomorphic to $B^2(\mu, \mu)$.
Consider the map
\[
\delta : \mathfrak{gl}_n \oplus \mathfrak{gl}_m \longrightarrow B^2(\mu,\mu), \qquad (g,h) \longmapsto \delta(g,h),
\]
which is surjective by definition of $B^2(\mu,\mu)$. Hence, by the first isomorphism theorem,
\[
B^2(\mu,\mu) \cong \frac{\mathfrak{gl}_n \oplus \mathfrak{gl}_m}{\ker \delta}.
\]
Let
\begin{align*}
\operatorname{Lie}(G_\mu) &= \{ (g, h) \in \mathfrak{gl}_n(\mathbb{F}) \oplus \mathfrak{gl}_m(\mathbb{F}) | (I + \epsilon g, I + \epsilon h) \in G_\mu(\mathbb{F}[\epsilon]) \} \\
&= \{ (g, h)\in \mathfrak{gl}_n(\mathbb{F}) \oplus \mathfrak{gl}_m(\mathbb{F}) | (I + \epsilon g, I + \epsilon h) \cdot \mu_{\mathbb{F}[\epsilon]} = \mu_{\mathbb{F}[\epsilon]} \}.
\end{align*}
By equation \eqref{12},
\[
(I + \epsilon g, I + \epsilon h) \cdot \mu_{\mathbb F[\epsilon]}
= \mu + \epsilon\, \delta(g,h).
\]
Thus $\delta(g,h) = 0$ if and only if
\[
(I + \epsilon g, I + \epsilon h) \cdot \mu_{\mathbb F[\epsilon]} = \mu_{\mathbb F[\epsilon]}.
\]
Therefore
\[
\ker \delta = \operatorname{Lie}(G_\mu),
\]
and so
\[
B^2(\mu,\mu) \cong \frac{\mathfrak{gl}_n \oplus \mathfrak{gl}_m}{\operatorname{Lie}(G_\mu)}.
\]
Since $(\mathrm{GL}_n \times \mathrm{GL}_m)/G_\mu \cong O(\mu)$, we have
\[
T_\mu O(\mu)
\cong T_e\bigl((\mathrm{GL}_n \times \mathrm{GL}_m)/G_\mu\bigr)
\cong \frac{\mathfrak{gl}_n \oplus \mathfrak{gl}_m}{\operatorname{Lie}(G_\mu)}.
\]
Combining these two isomorphisms gives
\[
T_\mu O(\mu) \cong B^2(\mu,\mu).
\]
Now, we prove the equivalence. Note that
\begin{equation}\label{eq1}
\dim B^2(\mu, \mu) = \dim T_\mu O(\mu) = \dim_\mu O(\mu) \leq \dim_\mu X \leq \dim T_\mu X = \dim Z_X^2(\mu, \mu),
\end{equation}
\medskip
\noindent\textbf{Sufficiency.}
If $H_X^2(\mu, \mu) = 0$,
then all inequalities in \eqref{eq1} are equalities.
The equality $\dim_\mu X = \dim T_\mu X$ implies that $\mu$ is a non-singular point of $X$.
Since the set of non-singular points in a scheme of finite type over a field is open,
the schemes $X$ and $O(\mu)$ are regular and have the same dimension in a neighbourhood of $\mu$.
As $O(\mu)$ is a locally closed subscheme of $X$,
we deduce that $O(\mu)$ and $X$ coincide locally at $\mu$.
Given another rational point $\mu' \in O(\mu)(\mathbb{F})$,
clearly $O(\mu') = O(\mu)$ and $H_X^2(\mu', \mu') \cong H_X^2(\mu, \mu)$, which is assumed to be zero.
By applying the above reasoning to
$\mu' \in O(\mu)(\mathbb{F})$, we have that $X$ and $O(\mu)$ coincide as schemes locally at each rational point of $O(\mu)$.
These open neighbourhoods cover $O(\mu)$ because any nonempty closed subset of $O(\mu)$ contains a closed point.
Therefore $O(\mu)$ is an open subscheme of $X$.

\medskip
\noindent\textbf{Necessity.}
Suppose that $O(\mu)$ is an open subscheme of $X$. Then
\[
T_\mu O(\mu) = T_\mu X.
\]
As $T_\mu O(\mu)\cong B^2(\mu,\mu)$, $T_\mu X=Z^2_X(\mu,\mu)$ and $B^2(\mu,\mu) \subseteq Z_X^2(\mu,\mu)$, we obtain
\[
B^2(\mu,\mu) = Z_X^2(\mu,\mu).
\]
Thus
\[
H_X^2(\mu,\mu) = \frac{Z_X^2(\mu,\mu)}{B^2(\mu,\mu)} = 0.
\]
\end{proof}

\paragraph{The scheme of Lie superalgebras.}
Let $(\mathfrak{g}=\mathfrak{g}_{\bar 0}\oplus \mathfrak{g}_{\bar 1},\mu)$ be an $(n \mid m)$-dimensional Lie superalgebra.
Fix a homogeneous basis $\{X_1,\dots,X_n|Y_1,\dots,Y_m\}$, where $X_i \in \mathfrak{g}_{\bar 0}$ and $Y_j \in \mathfrak{g}_{\bar 1}$.
The Lie super product $\mu$ is determined by its structure constants with respect to this basis:
\[
\begin{cases}
\mu(X_i, X_j) = \displaystyle\sum_{k=1}^{n} C_{i,j}^{k} X_k, & 1 \le i < j \le n, \\[1.2em]
\mu(X_i, Y_j) = \displaystyle\sum_{k=1}^{m} D_{i,j}^{k} Y_k, & 1 \le i \le n,\; 1 \le j \le m, \\[1.2em]
\mu(Y_i, Y_j) = \displaystyle\sum_{k=1}^{n} E_{i,j}^{k} X_k, & 1 \le i \le j \le m.
\end{cases}
\]
Since every set of structure constants must satisfy the polynomial equations given by the super skew-symmetry and the super Jacobi identity,
 $\mu$ corresponds to a point of $\mathbb{A}^{N}_{\mathbb{F}}$.
The map $\mu$ is called  an $(n \mid m)$-dimensional Lie superalgebra law.
Let $\mathcal{L}_{(n|m)}$ be the subscheme of $\mathbb{A}^{N}_{\mathbb{F}}$ consisting of all $(n \mid m)$-dimensional Lie superalgebra laws.
For $k \in \mathbb{N}$, let $\mathcal{N}_{(n|m),k} \subset \mathcal{L}_{(n|m)}$ be the closed subscheme of $\mathcal{L}_{(n|m)}$
defined by the identity $\mu^{k}=0$; clearly $\mathcal{N}_{(n|m),k} \subseteq \mathcal{N}_{(n|m),k+1}$.

Let $\mathrm{GL}_n(\mathfrak{g}_{\bar 0})$ (resp. $\mathrm{GL}_m(\mathfrak{g}_{\bar 1})$) be the general linear group on $\mathfrak{g}_{\bar 0}$ (resp. $\mathfrak{g}_{\bar 1}$).
For $g = (g_0, g_1) \in \mathrm{GL}_n(\mathfrak{g}_{\bar 0}) \times \mathrm{GL}_m(\mathfrak{g}_{\bar 1})$,
the action of $g$ on $\mathfrak{g}$ is given by
\[
g\cdot(x + u) = g_0 x + g_1 u, \qquad x \in \mathfrak{g}_{\bar 0},\; u \in \mathfrak{g}_{\bar 1}.
\]
For $\mu \in \mathcal{L}_{(n|m)}$, define $g \cdot \mu$ by
\[
(g \cdot \mu)(a, b) = g\Big( \mu\big( g^{-1} (a),\; g^{-1} (b) \big) \Big), \qquad a,b \in \mathfrak{g}.
\]
It is easy to see that the orbit of $\mu$ under the action of $\mathrm{GL}_n(\mathfrak{g}_{\bar 0}) \times \mathrm{GL}_m(\mathfrak{g}_{\bar 1})$ is contained in $\mathcal{L}_{(n|m)}$.
Let $\mathcal{L}'$ be a $\mathrm{GL}_n(\mathfrak{g}_{\bar 0}) \times \mathrm{GL}_m(\mathfrak{g}_{\bar 1})$-invariant subscheme of $\mathcal{L}_{(n|m)}$.
A Lie superalgebra $(\mathfrak{g},\mu)$ is called \emph{rigid} in $\mathcal{L}'$ if its orbit $\mathcal{O}(\mu)$ is an open subset in $\mathcal{L}'$.

Remark. Over an algebraically closed field of characteristic zero, the definition of rigidity in the full variety $\mathcal{L}_{(n|m)}$ does not conflict with the definition of rigidity given earlier.

By definition, for $\mu\in \mathcal{L}_{(n|m)}$,
we have
\begin{equation*}
Z_{\mathcal{L}_{(n|m)}}^{2}(\mu,\mu)=\{\omega| \omega\in \mathcal{B}(\mathbb{F}),\ \sum_{\mathrm{cyc}} (-1)^{\xi_{x,y,z}}(\omega\circ\mu+\mu\circ\omega)(x,y,z) = 0\text{ for } x,y,z \in \mathfrak{g}_{\overline{0}}\cup \mathfrak{g}_{\overline{1}} \}.
\end{equation*}
By Theorem \ref{rigid-cohom}, we have the following corollary.
\begin{corollary}
Let \(\mu \in \mathcal{L}_{(n|m)}\). If \(H_{\mathcal{L}_{(n|m)}}^{2}(\mu,\mu) = 0\), then \(\mu\) is rigid in \(\mathcal{L}_{(n|m)}\).
\end{corollary}
\paragraph{The scheme of $k$-step nilpotent Lie superalgebras.}
Let $k\geq1$ and $\mathcal{N}_{(n|m),k}\subseteq \mathcal{L}_{(n|m)}$ be the closed subscheme such that
\begin{equation*}
\mu^{k}(x_{1},\ldots,x_{k+1})=0,\ \forall x_{1},\ldots,x_{k+1}\in \mathfrak{g}.
\end{equation*}
A Lie superalgebra $(\mathfrak g,\mu)$ is called \emph{$k$-rigid} if it is rigid in $\mathcal{N}_{(n|m),k}$.
For $\mu\in \mathcal{N}_{(n|m),k}$,
let $Z_{\mathcal{N}_{(n|m),k}}^{2}(\mu,\mu)$ be the set of those $\omega\in Z_{\mathcal{L}_{(n|m)}}^{2}(\mu,\mu)$
such that $\mu+\varepsilon\omega$ is $k$-step nilpotent on $\mathfrak{g}\otimes_{\mathbb{F}}\mathbb{F}[\varepsilon]/(\varepsilon^{2})$.
For such an $\omega$, we have
\begin{equation*}
(\mu+\varepsilon\omega)^{k}(x_{1},\ldots,x_{k+1})=\mu^{k}(x_{1},\ldots,x_{k+1})+\varepsilon \eta_{k}\omega(x_{1},\ldots,x_{k+1}),
\end{equation*}
where $$\eta_{k}\omega(x_{1},\ldots,x_{k+1})=\sum_{i=1}^{k}\mu^{k-i}(\omega(\mu^{i-1}(x_{1},\ldots,x_{i}),x_{i+1}),x_{i+2},\ldots,x_{k+1}).$$
Since \(\mu^k(x_1, \ldots, x_{k+1}) = 0\), we obtain that
\begin{equation*}
Z_{\mathcal{N}_{(n|m),k}}^{2}(\mu,\mu) = \{ \omega \in Z_{\mathcal{L}_{(n|m)}}^{2}(\mu,\mu)| \eta_k \omega = 0 \}.
\end{equation*}
We define
\begin{equation*}
H_{{\mathcal{N}_{(n|m),k}}}^{2}(\mu,\mu) = \frac{Z_{\mathcal{N}_{(n|m),k}}^{2}(\mu,\mu)}{B^2(\mu, \mu)}.
\end{equation*}
Applying Theorem \ref{rigid-cohom} to the subscheme $\mathcal{N}_{(n|m),k}$, we obtain the following corollary.
\begin{corollary}\label{cor11}
Let $\mu \in \mathcal{N}_{(n|m),k}$. If $H_{{\mathcal{N}_{(n|m),k}}}^{2}(\mu,\mu) = 0$, then $\mu$ is $k$-rigid.
\end{corollary}

\subsection{Rigidity of  the free $k$-step nilpotent Lie superalgebras}\label{freealgebra}
Next, let us recall the free Lie superalgebras.
For details, see \cite{Infinite2,Infinite}.
Let $X=X_{\overline{0}}\cup X_{\overline{1}}$ be a $\mathbb{Z}_{2}$-graded set, i.e.
$X_{\overline{0}}\cap X_{\overline{1}}=\varnothing$ and $|x|=i$ for $x\in X_{i}$, $i=\overline{0},\overline{1}$.
We construct successively the free magma $M(X)$, the free superalgebra $A(X)$,
the free Lie superalgebra $(L(X), \mu)$, and the free $k$-step nilpotent Lie superalgebra $(L_{(k)}(X), \mu)$.

\vspace{1em}
\noindent\textbf{The free magma}
on $X$ is the set $(M(X),\mu)$ with a map `$\mu$',
\[
M(X) = \bigcup_{i \in \mathbb{N}} M_i(X),
\]
where $M_1(X) = X$ and for $i \geq 2$, $M_i(X) = \{ \mu(p,q) \mid p \in M_s(X), q \in M_t(X),\ s,t\in \mathbb{N},\ s + t = i \}$. The elements of $M_i(X)$ are said to be of length $i$.
We set $|\mu(x_{1},x_{2})|=|x_{1}|+|x_{2}|$.

\vspace{1em}
\noindent\textbf{The free superalgebra}
 on $X$ is the superalgebra $(A(X),\mu)$ built on the linear space spanned by the set $M(X)$ with the bilinear product induced by $\mu$.
Clearly, it is naturally $\mathbb{Z}$-graded and $\mathbb{Z}_{2}$-graded
\[
A(X) = \bigoplus_{i=1}^\infty A_i(X)= (\bigoplus_{i=1}^\infty A_i(X))_{\overline{0}}\oplus (\bigoplus_{i=1}^\infty A_i(X))_{\overline{1}},
\]
where $A_i(X)$ is a linear space generated by the set $M_i(X)$. Notice that $\mu (A_{i}(X), A_{j}(X)) \subseteq A_{i+j}(X)$.
The elements of $A_i(X)$ are said to be of degree $i$.

\vspace{1em}
\noindent\textbf{The free Lie superalgebra}
 on $X$ is the Lie superalgebra $(L(X), \mu)$, constructed as the quotient algebra
\[
L(X) = \frac{A(X)}{I},
\]
where $I$ is the ideal generated by the set
\[
\{ \mu(a, b) + (-1)^{|a||b|} \mu(b,a) \mid a,b \in A(X)_{\overline{0}}\cup A(X)_{\overline{1}} \} \cup \{ \sum_{\mathrm{cyc}} (-1)^{\xi_{a,b,c}}\mu^{2}(a,b,c) \mid a,b,c \in  A(X)_{\overline{0}}\cup A(X)_{\overline{1}}\}.
\]
The quotient projection is $\pi: A(X) \to L(X)$.
Obviously, $L(X)$ is naturally $\mathbb{Z}$-graded and $\mathbb{Z}_{2}$-graded
\[
L(X) = \bigoplus_{i=1}^\infty L_i(X)=(\bigoplus_{i=1}^\infty L_i(X))_{\overline{0}}\oplus (\bigoplus_{i=1}^\infty L_i(X))_{\overline{1}},
\]
where $L_i(X) = \pi(A_i(X))$, $i\in \mathbb{N}$.

\vspace{1em}
\noindent\textbf{The free $k$-step nilpotent Lie superalgebra}
 on $X$ is the Lie superalgebra $(L_{(k)}(X), \mu)$, constructed as the quotient algebra
\[
L_{(k)}(X) = \frac{L(X)}{L^{k+1}(X)},\ k\geq 1,
\]
where
\[
L^{k+1}(X) = \bigoplus_{i=k+1}^\infty L_i(X).
\]
The quotient projection is $\tau: L(X) \to L_{(k)}(X)$. Obviously, $L_{(k)}(X)$ is naturally $\mathbb{Z}$-graded and $\mathbb{Z}_{2}$-graded
\[
L_{(k)}(X) = \bigoplus_{i=1}^k L_i(X)=(\bigoplus_{i=1}^k L_i(X))_{\overline{0}}\oplus (\bigoplus_{i=1}^k L_i(X))_{\overline{1}},
\]
Finally, we denote by $\pi_k = \tau \circ \pi$ the composition
\[
\pi_k: A(X) \to L(X) \to L_{(k)}(X).
\]

\vspace{1em}
\noindent\textbf{A Hall basis for a free Lie superalgebra}

Using the above notation, let us recall the Hall basis for the free Lie superalgebra $(L(X), \mu)$ and free $k$-step nilpotent Lie superalgebra $(L_{(k)}(X), \mu)$.
Fix a total order $<$ on the generating set $X$. Next, we define the subset $\mathcal{H}$ of basic commutators recursively by weight:

\begin{itemize}[label={}]
\item \textbf{Weight $1$.} The basic commutators of weight $1$ are the elements $a\in X$, which are ordered by $<$.

\item \textbf{Weight $2$.} The basic commutators of weight $2$ are the elements $\mu(a,b)$ where $a,b\in X$ and $a>b$.
These are ordered arbitrarily among themselves, and so that they follow basic commutators of weight one.

\item \textbf{Weight $3$.} The basic commutators of weight $3$ are the elements $\mu^{2}(a,b,c)$ where $a,b,c\in X$ and $a>b\leq c$.
The basic commutators of weight three are ordered arbitrarily among themselves, and so that they follow the basic commutators of weight two.

\item \textbf{Weight $k>3$.} If $k>3$ the basic commutators of weight $k$ are the commutators $\mu(c,d)$
where for some $u_{1},u_{2}\in \mathbb{N}$ such that $u_{1}+u_{2}=k$ and
\begin{enumerate}[label=(\arabic*)]
        \item $c,d$ are basic commutators of weight $u_{1},u_{2}$ respectively,
        \item $c>d$,
        \item if $c=\mu(e,f)$, then $f\leq d$.
\end{enumerate}
The basic commutators of weight $k$ are then ordered arbitrarily among themselves, and so that they follow the basic commutators of weight $k-1$.
The weight of $x\in \mathcal{H}$ is denoted by $\mathrm{wt}(x)$.
\end{itemize}
We denote the basic commutators of weight $k$ by $\mathcal{H}_k$, and $\mathcal{H}=\bigcup_{k=1}^{\infty}\mathcal{H}_k$.
Let
$$
\mathcal{H}^{\mathrm{ext}} = \mathcal{H} \sqcup \left\{ \mu(w,w) \mid w \in \mathcal{H},\ |w| = \bar{1} \right\},
$$
and
$$\mathcal{H}^{\mathrm{ext}}_{\leq k}=\bigcup_{j=1}^{k}\mathcal{H}_j \sqcup \left\{ \mu(w,w) \mid w \in \mathcal{H},\ |w| = \bar{1},\ 2\mathrm{wt}(w)\leq k \right\}.$$
A proof that $\mathcal{H}^{\mathrm{ext}}$ forms a basis for $L(X)$ can be found in \cite{Infinite}.
By definition of free $k$-step nilpotent Lie superalgebra,
$\mathcal{H}^{\mathrm{ext}}_{\leq k}$ is a Hall basis of $(L_{(k)}(X), \mu)$.

For an $(n|m)$-dimensional Lie superalgebra $(\mathfrak{g},\mu)$ with $\mathrm{dim}\mathfrak{g}_{\overline{0}}\geq2$,
we construct a deformation of $\mu$.
Fix two linearly independent elements $a_1,a_2 \in \mathfrak{g}_{\overline{0}}$ and a $\mathbb{Z}_2$-graded subspace $\mathfrak{h}$ such that
\[
\mathfrak{g} = \operatorname{span}\{a_1,a_2\} \oplus \mathfrak{h}.
\]
Let $\{h_3,\dots,h_{n+m}\}$ be a homogeneous basis of $\mathfrak{h}$. Then
\[
B = \{a_1,a_2,h_3,\dots,h_{n+m}\}
\]
is a homogeneous basis of $\mathfrak{g}$.
Let $B^* = \{a_1^*,a_2^*,h_3^*,\dots,h_{n+m}^*\}$ be the dual basis of $B$.
Hence, for every $x \in \mathfrak{g}$, there is a unique $x_{\mathfrak{h}} \in \mathfrak{h}$ such that
\[
x = a_1^*(x)a_1 + a_2^*(x)a_2 + x_{\mathfrak{h}}.
\]
We denote the linear map $x \mapsto x_{\mathfrak{h}}$ by $\pi_{\mathfrak{h}}$.
For an element $\omega \in \mathfrak{g}_{\overline{0}}$, consider the bilinear map $\varphi = a_1^* \wedge a_2^* \otimes \omega$.
For any homogeneous elements $u,v \in \mathfrak{g}$,
\[
\begin{aligned}
(a_1^* \wedge a_2^* \otimes \omega)(u,v) = (a_1^*(u)a_2^*(v) - (-1)^{|u||v|}a_2^*(u)a_1^*(v))\omega.
\end{aligned}
\]
Let $(\mathfrak{g},\mu)$ be a Lie superalgebra.
For a subalgebra $(\mathfrak{h}, \mu)$ of $(\mathfrak{g},\mu)$, its centralizer is
$$Z_{\mathfrak{g}}(\mathfrak{h})=\{u\in \mathfrak{g}| \mu(u,h)=0\ \mathrm{for}\ \mathrm{every}\ h\in \mathfrak{h}\}.$$
Let $V$ be a superspace with dual space $V^{\ast}$. Given $f,g,h\in V^{\ast}$, $f\cdot g$ and $f\cdot g\cdot h$ are the bilinear and trilinear maps defined by
$f\cdot g(x,y)=f(x)g(y)$ and $f\cdot g\cdot h(x,y,z)=f(x)g(y)h(z)$, for $x,y,z\in V$.
\begin{theorem}\label{theorem.deform}
Let $(\mathfrak{g},\mu)$ be a Lie superalgebra. If there exist two linearly independent elements $a_1,a_2 \in \mathfrak{g}_{\overline{0}}$ and a subalgebra $\mathfrak{h}$ such that
$\mathfrak{g} = \mathrm{span}_{\mathbb{F}}\{ a_1,a_2\} \oplus \mathfrak{h}$ and $a_1^* \circ \mathrm{ad}_{a_1} + a_2^* \circ \mathrm{ad}_{a_2}$ vanishes on $\mathfrak{h}$,
then for any $\omega \in Z_{\mathfrak{g}}(\mathfrak{h})_{\overline{0}}$,
\[
\mu_t = \overline{\mu} + t\overline{(a_1^* \wedge a_2^* \otimes \omega)}
\]
is a deformation of $\mu$.
\end{theorem}

\begin{proof}
Let $\varphi=a_1^* \wedge a_2^* \otimes \omega$. Obviously, $(\overline{\mathfrak{g}},\overline{\varphi})$ is a Lie superalgebra.
It remains to show that for all homogeneous elements $x,y,z\in (\overline{\mathfrak{g}})_{\overline{0}}\cup (\overline{\mathfrak{g}})_{\overline{1}}$,
\[
\sum_{\mathrm{cyc}}(-1)^{\xi_{x,y,z}}(\overline{\mu} \circ \overline{\varphi}(x,y,z) + \overline{\varphi} \circ \overline{\mu}(x,y,z)) = 0.
\]
We show that $\sum_{\mathrm{cyc}} (-1)^{\xi_{x,y,z}}\overline{\mu} \circ \overline{\varphi}(x,y,z) = 0$ and $\sum_{\mathrm{cyc}} (-1)^{\xi_{x,y,z}}\overline{\varphi} \circ \overline{\mu}(x,y,z) = 0$.

\[
\begin{aligned}
\sum_{\mathrm{cyc}}&(-1)^{\xi_{x,y,z}}(\overline{\mu} \circ \overline{\varphi})(x,y,z)\\
&= \sum_{\mathrm{cyc}}(-1)^{\xi_{x,y,z}}\mu( (a_1^*a_2^* - (-1)^{|x||y|}a_2^*a_1^*)(x,y)\omega,a_1^*(z)a_1 + a_2^*(z)a_2 + z_{\mathfrak{h}}) \\
&= \sum_{\mathrm{cyc}}\left( (a_1^*a_2^* - a_2^*a_1^*)a_1^* \right)(x_{\overline{0}},y_{\overline{0}},z_{\overline{0}})\, \mu(\omega,a_1) \\
&\quad + \sum_{\mathrm{cyc}}\left( (a_1^*a_2^* - a_2^*a_1^*)a_2^* \right)(x_{\overline{0}},y_{\overline{0}},z_{\overline{0}})\, \mu(\omega,a_2) \\
&\quad + \sum_{\mathrm{cyc}}(a_1^*a_2^* - (-1)^{|x||y|}a_2^*a_1^*)(x,y)\, \mu(\omega,z_{\mathfrak{h}})\\
&= 0.
\end{aligned}
\]
Write
\[
\begin{aligned}
x &= a_1^*(x)a_1 + a_2^*(x)a_2 + x_\mathfrak{h}, \\
y &= a_1^*(y)a_1 + a_2^*(y)a_2 + y_\mathfrak{h}.
\end{aligned}
\]
Then
\[
\begin{aligned}
\ \mu(x,y) = &\left( a_1^*(x)a_2^*(y) - a_2^*(x)a_1^*(y)\right) \mu(a_1,a_2)\\
& + \mu(x_{\mathfrak{h}},y_{\mathfrak{h}}) + a_1^*(x)\mu(a_1,y_{\mathfrak{h}}) \\
& + a_2^*(x)\mu(a_2,y_{\mathfrak{h}}) + a_1^*(y)\mu(x_{\mathfrak{h}},a_1) + a_2^*(y)\mu(x_{\mathfrak{h}},a_2).
\end{aligned}
\]
Since $\mu(x_{\mathfrak{h}},y_{\mathfrak{h}}) \in {\mathfrak{h}}$, we obtain
\[
\begin{aligned}
&\sum_{\mathrm{cyc}} (-1)^{\xi_{x,y,z}}\overline{\varphi} \circ \overline{\mu}(x,y,z)\\
&= \sum_{\mathrm{cyc}} (-1)^{\xi_{x,y,z}}\left( a_1^*(x)a_2^*(y) - a_2^*(x)a_1^*(y) \right) \overline{\varphi}(\mu(a_1,a_2),z)\\
& + \sum_{\mathrm{cyc}} (-1)^{\xi_{x,y,z}}a_1^*(x)\overline{\varphi}(\mu(a_1,y_{\mathfrak{h}}),z) + \sum_{\mathrm{cyc}} (-1)^{\xi_{x,y,z}}a_2^*(x)\overline{\varphi}(\mu(a_2,y_\mathfrak{h}),z)\\
& - \sum_{\mathrm{cyc}} (-1)^{\xi_{x,y,z}}a_1^*(y)\overline{\varphi}(\mu(a_1,x_{\mathfrak{h}}),z) - \sum_{\mathrm{cyc}} (-1)^{\xi_{x,y,z}}a_2^*(y)\overline{\varphi}(\mu(a_2,x_{\mathfrak{h}}),z).
\end{aligned}
\]
The first term is
$$
\begin{aligned}
S_1(x,y,z) =& \sum_{\mathrm{cyc}} (-1)^{\xi_{x,y,z}}\left( a_1^*(x)a_2^*(y) - a_2^*(x)a_1^*(y) \right) \overline{\varphi}(\mu(a_1,a_2),z)\\
=& \sum_{\mathrm{cyc}} (-1)^{\xi_{x,y,z}} \left( a_1^*(x)a_2^*(y) - a_2^*(x)a_1^*(y) \right) \\
&\left(a_1^*(\mu(a_1,a_2))a_2^*(z) - (-1)^{(|a_{1}|+|a_{2}|)|z|}a_2^*(\mu(a_1,a_2))a_1^*(z)\right)\omega\\
=&\sum_{\mathrm{cyc}} (-1)^{\xi_{x,y,z}}\left( (a_1^* \cdot a_2^* - a_2^* \cdot a_1^*) \cdot a_2^* \right)(x,y,z)\, a_1^*(\mu(a_1,a_2))\omega \\
-& \sum_{\mathrm{cyc}} (-1)^{\xi_{x,y,z}}\left( (a_1^* \cdot a_2^* - a_2^* \cdot a_1^*) \cdot a_1^* \right)(x,y,z)\, a_2^*(\mu(a_1,a_2))\omega\\
=&0.
\end{aligned}
$$
The sum of the second and fourth terms is
\[
\begin{aligned}
S_{24}(x,y,z) =& \sum_{\mathrm{cyc}} (-1)^{\xi_{x,y,z}}a_1^*(x)\overline{\varphi}(\mu(a_1,y_{\mathfrak{h}}),z)-\sum_{\mathrm{cyc}} (-1)^{\xi_{x,y,z}}a_1^*(y)\overline{\varphi}(\mu(a_1,x_{\mathfrak{h}}),z)\\
=& \sum_{\mathrm{cyc}} (-1)^{\xi_{x,y,z}}\left( a_1^* \cdot (a_1^* \circ \mathrm{ad}_{a_1} \circ \pi_{\mathfrak{h}})
 - (a_1^* \circ \mathrm{ad}_{a_1} \circ \pi_{\mathfrak{h}}) \cdot a_1^* \right) \cdot a_2^* (x,y,z)\omega \\
+& \sum_{\mathrm{cyc}} \left( (a_2^* \circ \mathrm{ad}_{a_1} \circ \pi_{\mathfrak{h}}) \cdot a_1^*
- a_1^* \cdot (a_2^* \circ \mathrm{ad}_{a_1} \circ \pi_{\mathfrak{h}}) \right) \cdot (-1)^{|x||z|+|y||z|}a_1^* (x,y,z)\omega\\
=& \sum_{\mathrm{cyc}} \left( a_1^* \cdot (a_1^* \circ \mathrm{ad}_{a_1} \circ \pi_{\mathfrak{h}})
 - (a_1^* \circ \mathrm{ad}_{a_1} \circ \pi_{\mathfrak{h}}) \cdot a_1^* \right) \cdot a_2^* (x,y,z)\omega. \\
\end{aligned}
\]
The sum of the third and fifth terms is
\[
\begin{aligned}
S_{35}(x,y,z) =& \sum_{\mathrm{cyc}} (-1)^{\xi_{x,y,z}}a_2^*(x)\overline{\varphi}(\mu(a_2,y_\mathfrak{h}),z)-\sum_{\mathrm{cyc}} (-1)^{\xi_{x,y,z}}a_2^*(y)\overline{\varphi}(\mu(a_2,x_{\mathfrak{h}}),z)\\
=&\sum_{\mathrm{cyc}} (-1)^{\xi_{x,y,z}}\left( a_2^* \cdot (a_1^* \circ \mathrm{ad}_{a_2} \circ \pi_{\mathfrak{h}})
 - (a_1^* \circ \mathrm{ad}_{a_2} \circ \pi_{\mathfrak{h}}) \cdot a_2^* \right) \cdot a_2^* (x,y,z)\omega\\
+&\sum_{\mathrm{cyc}} \left( (a_2^* \circ \mathrm{ad}_{a_2} \circ \pi_{\mathfrak{h}}) \cdot a_2^*
- a_2^* \cdot (a_2^* \circ \mathrm{ad}_{a_2} \circ \pi_{\mathfrak{h}}) \right) \cdot (-1)^{|x||z|+|y||z|}a_1^* (x,y,z)\omega.\\
=&\sum_{\mathrm{cyc}} \left( (a_2^* \circ \mathrm{ad}_{a_2} \circ \pi_{\mathfrak{h}}) \cdot a_2^*
- a_2^* \cdot (a_2^* \circ \mathrm{ad}_{a_2} \circ \pi_{\mathfrak{h}}) \right) \cdot a_1^* (x,y,z)\omega.
\end{aligned}
\]
Observe that for any $f,g,h \in (\overline{\mathfrak{g}})_{\overline{0}}^*$,
\[
\begin{aligned}
\sum_{\mathrm{cyc}} (f \cdot g - g \cdot f) \cdot h(x,y,z) = -\sum_{\mathrm{cyc}} (f \cdot h - h \cdot f) \cdot g(x,y,z).
\end{aligned}
\]
By hypothesis, $a_1^* \circ \mathrm{ad}_{a_1} \circ \pi_\mathfrak{h} = -a_2^* \circ \mathrm{ad}_{a_2} \circ \pi_\mathfrak{h}$. Hence
\[
S_{24} + S_{35} = 0
\]
and therefore
\[
\sum_{\mathrm{cyc}} (-1)^{\xi_{x,y,z}}\overline{\varphi} \circ \overline{\mu}(x,y,z) = 0
\]
Thus $\mu_t = \overline{\mu} + t\overline{(a_1^* \wedge a_2^* \otimes \omega)}$ is a deformation of $\mu$.
\end{proof}

\begin{corollary}\label{corollary2.7}
Let $(\mathfrak{g},\mu)$ be a nilpotent Lie superalgebra and $\mathfrak{h}$ be a subalgebra satisfying
$\mathfrak{g} = \mathrm{Span}_{\mathbb{F}} \{a_1,a_2\} \oplus \mathfrak{h}$ for two linearly independent elements $a_1,a_2 \in \mathfrak{g}_{\overline{0}}$.
Then for any $\omega \in Z_{\mathfrak{g}}(\mathfrak{h})_{\overline{0}}$,
\[
\mu_t = \overline{\mu} + t\overline{(a_1^* \wedge a_2^* \otimes \omega)}
\]
is a deformation of $\mu$.
\end{corollary}

\begin{proof}
Since $\mathfrak{g}$ and $\mathfrak{h}$ are nilpotent Lie superalgebras, we have $\mathrm{tr}(\mathrm{ad}_x) = 0$,
for all $x \in \mathfrak{g}$, and $\mathrm{tr}(\mathrm{ad}^\mathfrak{h}_{h}) = 0$, for all $h \in \mathfrak{h}$. From
\[
\mathrm{tr}(\mathrm{ad}_h) = a_1^*(\mu(h,a_1)) + a_2^*(\mu(h,a_2)) + \mathrm{tr}(\mathrm{ad}^\mathfrak{h}_h),
\]
it follows that
\[
0 = a_1^* \circ \mathrm{ad}_{a_1}(h) + a_2^* \circ \mathrm{ad}_{a_2}(h).
\]
Thus $\mu_t$ is a deformation by Theorem \ref{theorem.deform}.
\end{proof}

Remark. Fix $\mathfrak{h}$ and $\omega$ as in Corollary \ref{corollary2.7}.
Suppose that
\[
b_1=\alpha a_1+\beta a_2,\qquad
b_2=\gamma a_1+\delta a_2,
\]
where $\Delta=\alpha\delta-\beta\gamma\ne0$. Let $b_1^*,b_2^*$ be the dual basis of $b_1,b_2$.
Then
\[
b_1^*\wedge b_2^*=\Delta^{-1}a_1^*\wedge a_2^*.
\]
Consequently, the new deformation is
\[
\nu_t=\mu+t(b_1^*\wedge b_2^*\otimes\omega)=\mu_{t/\Delta}.
\]
Thus, for fixed $\mathfrak h$ and $\omega$, the construction is independent of the choice of complementary even elements
up to a non-zero rescaling of the parameter. This does not imply equivalence under a formal change of basis.
Moreover, Corollary \ref{corollary2.7} does not assert that changing $\mathfrak h$ or $\omega$ produces isomorphic deformations.

For $X=\{x_{1},\ldots,x_{p}|y_{1},\ldots,y_{q}\}$,
write $M(p|q)$, $A(p|q)$, $L(p|q)$ and $L_{(k)}(p|q)$ for $M(X)$, $A(X)$, $L(X)$ and $L_{(k)}(X)$, respectively.
\begin{theorem}\label{2step}
Let $p\geq2$, $q\geq1$, $k\geq2$.
The $(n|m)$-dimensional free $k$-step nilpotent Lie superalgebra on $p$ even and $q$
odd generators, $(L_{(k)}(p|q),\mu)$, is non-rigid in $\mathcal{N}_{(n|m),k+1}$.
\end{theorem}

\begin{proof}
Let $X = \{x_1,\dots,x_p\}$ and $Y = \{y_1,\dots,y_q\}$ be the even and odd generators of $L_{(k)}(p|q)$,
equipped with the total order
$x_1 < \dots < x_p < y_1 < \dots < y_q$.
Let $\mathcal{H}^{\mathrm{ext}}_{\leq k}$ be the Hall basis associated to this order. Set
\[
a_1 = x_1, \qquad
a_2 = c_k = \mu(\cdots\mu(\mu(x_2,x_1),x_1),\dots,x_1) \in L^{k}(p|q),
\]
where $L^{k}(p|q)$ is the $k$-th term of the descending central series of $L_{(k)}(p|q)$.
Let $\mathfrak{h} = \operatorname{span}(\mathcal{H}^{\mathrm{ext}_{\leq k}}\setminus \{a_1,a_2\})$, which is a subalgebra. Then
\[
L_{(k)}(p|q) = \operatorname{span}\{a_1,a_2\} \oplus \mathfrak{h}.
\]
If $k=2$, let $y=\mu(y_{1},y_{1})$.
Then $y$ and $c_{2}$  are linearly independent.
If $k>2$, let $y=\mu(\cdots\mu(\mu(x_2,x_1),x_2),\dots,x_2) \in L^{k}(p|q)$.
Then $y$ and $c_{k}$  are linearly independent.
Hence, by Corollary \ref{corollary2.7}, we consider the deformation of $L_{(k)}(p|q)$ given by
\[
\mu_t = \overline{\mu} + t\overline{(a_1^* \wedge a_2^* \otimes y)}.
\]
If $t \neq 0$, $\mu_{t}(a_1, a_2) = t y \neq 0$, so that $(L_{(k)}(p|q), \mu_t)$ is not a $k$-step nilpotent Lie superalgebra.
By definition of the Hall basis, $(L_{(k)}(p|q),\mu_{t})$ is a $k+1$-step nilpotent Lie superalgebra.
Hence $(L_{(k)}(p|q), \mu_t)$ is a non-trivial deformation of $(L_{(k)}(p|q), \mu)$,
and therefore it is non-rigid in $\mathcal{N}_{(n|m),k+1}$.
\end{proof}
\begin{theorem}\label{kstepnil}
The $(n|m)$-dimensional free $k$-step nilpotent Lie superalgebra on $p$ even and $q$
odd generators, $(L_{(k)}(p|q),\mu)$, is $k$-rigid.
\end{theorem}
\begin{proof}
According to Corollary \ref{cor11}, it suffices to prove that $H^2_{\mathcal{N}_{(n|m),k}}(\mu, \mu) = 0$.

Let $\sigma \in Z_{{\mathcal{N}_{(n|m),k}}}^{2}(\mu,\mu)$.
We show that there exists an even linear map $f: L_{(k)}(p|q)\rightarrow L_{(k)}(p|q)$ such that $\sigma = df$.
Define a linear map $f : A(p|q) \to L_{(k)}(p|q)$ recursively on the basis $M(p|q)$ of $A(p|q)$ by
\begin{align*}
&f(x)=0 , \text{ for all }x\in M_{1}(p|q),\\
f(\mu(x,y))=&\mu(f(x),\pi_{k}(y))+\mu(\pi_{k}(x),f(y))-\sigma(\pi_{k}(x),\pi_{k}(y)), \text{ for all }x,y\in A(p|q).
\end{align*}
For $x,y,z\in A(p|q)_{\overline{0}}\cup A(p|q)_{\overline{1}}$, we have
\begin{align*}
&f(\mu(x,y)+(-1)^{|x||y|}\mu(y,x))\\
&=\mu(f(x),\pi_{k}(y))+\mu(\pi_{k}(x),f(y))-\sigma(\pi_{k}(x),\pi_{k}(y))\\
&+(-1)^{|x||y|}\mu(f(y),\pi_{k}(x))+(-1)^{|x||y|}\mu(\pi_{k}(y),f(x))-(-1)^{|x||y|}\sigma(\pi_{k}(y),\pi_{k}(x))\\
&=\mu(f(x),\pi_{k}(y))+(-1)^{|x||y|}\mu(\pi_{k}(y),f(x))+\mu(\pi_{k}(x),f(y))+(-1)^{|x||y|}\mu(f(y),\pi_{k}(x))\\
&-\sigma(\pi_{k}(x),\pi_{k}(y))-(-1)^{|x||y|}\sigma(\pi_{k}(y),\pi_{k}(x))\\
&=0
\end{align*}
\begin{align*}
f&(\sum_{\mathrm{cyc}}(-1)^{\xi_{x,y,z}}\mu^{2}(x,y,z))\\
=&(-1)^{|x||z|}(\mu(f(\mu(x,y)),\pi_{k}(z))+\mu(\pi_{k}(\mu(x,y)),f(z))-\sigma(\pi_{k}(\mu(x,y)),\pi_{k}(z)))\\
&+(-1)^{|y||x|}(\mu(f(\mu(y,z)),\pi_{k}(x))+\mu(\pi_{k}(\mu(y,z)),f(x))-\sigma(\pi_{k}(\mu(y,z)),\pi_{k}(x)))\\
&+(-1)^{|z||y|}(\mu(f(\mu(z,x)),\pi_{k}(y))+\mu(\pi_{k}(\mu(z,x)),f(y))-\sigma(\pi_{k}(\mu(z,x)),\pi_{k}(y)))\\
=&(-1)^{|x||z|}(\mu^{2}(f(x),\pi_{k}(y),\pi_{k}(z))+\mu^{2}(\pi_{k}(x),f(y),\pi_{k}(z))-\mu(\sigma(\pi_{k}(x),\pi_{k}(y)),\pi_{k}(z)))\\
&+(-1)^{|y||x|}(\mu^{2}(f(y),\pi_{k}(z),\pi_{k}(x))+\mu^{2}(\pi_{k}(y),f(z),\pi_{k}(x))-\mu(\sigma(\pi_{k}(y),\pi_{k}(z)),\pi_{k}(x)))\\
&+(-1)^{|z||y|}(\mu^{2}(f(z),\pi_{k}(x),\pi_{k}(y))+\mu^{2}(\pi_{k}(z),f(x),\pi_{k}(y))-\mu(\sigma(\pi_{k}(z),\pi_{k}(x)),\pi_{k}(y)))\\
&+(-1)^{|x||z|}(\mu^{2}(\pi_{k}(x),\pi_{k}(y),f(z))-\sigma(\mu(\pi_{k}(x),\pi_{k}(y)),\pi_{k}(z)))\\
&+(-1)^{|y||x|}(\mu^{2}(\pi_{k}(y),\pi_{k}(z),f(x))-\sigma(\mu(\pi_{k}(y),\pi_{k}(z)),\pi_{k}(x)))\\
&+(-1)^{|z||y|}(\mu^{2}(\pi_{k}(z),\pi_{k}(x),f(y))-\sigma(\mu(\pi_{k}(z),\pi_{k}(x)),\pi_{k}(y)))\\
=&\sum_{\mathrm{cyc}}(-1)^{\xi_{x,y,z}}\mu^{2}(f(x),\pi_{k}(y),\pi_{k}(z))+\sum_{cyc}(-1)^{\xi_{x,y,z}}\mu^{2}(\pi_{k}(x),f(y),\pi_{k}(z))\\
&+\sum_{\mathrm{cyc}}(-1)^{\xi_{x,y,z}}\mu^{2}(\pi_{k}(x),\pi_{k}(y),f(z))\\
&-(\sum_{\mathrm{cyc}} (-1)^{\xi_{x,y,z}}\sigma(\mu(\pi_{k}(x),\pi_{k}(y)),\pi_{k}(z))
+\sum_{\mathrm{cyc}}(-1)^{\xi_{x,y,z}}\mu(\sigma(\pi_{k}(x),\pi_{k}(y)),\pi_{k}(z)))\\
=&0.
\end{align*}
Therefore, $f$ induces a linear map $f:L(p|q)\rightarrow L_{(k)}(p|q)$. The map satisfies, for any $u,v\in L(p|q)$,
\[
f(\mu(u, v)) = \mu(f(u), \tau(v)) + \mu(\tau(u), f(v)) - \sigma(\tau(u), \tau(v)).
\]

If we can prove that $f(L^{k+1}(p|q))=0$, then it will induce a linear map $f:L_{(k)}(p|q)\rightarrow L_{(k)}(p|q)$ satisfying, for any $u,v\in L_{(k)}(p|q)$,
\[
f(\mu(u, v)) = \mu(f(u), v) + \mu(u, f(v)) - \sigma(u, v),
\]
which is precisely the condition $\sigma = d f$.

Next we prove that $f(L^{k+1}(p|q))=0$. It suffices to show that $f \circ \mu^i = 0$ on tuples of generators for all $i \geq k$.

We claim that for all $i \geq 1$, the following identity holds on tuples of generators:
\[
f \circ \mu^i = -\sum_{j=0}^{i-1} \mu^{i-1-j} \circ \sigma \circ \mu^j.
\]
The proof proceeds by induction on $i$.

For $i = 1$ and homogeneous $x, y \in X$, since $f(x) = f(y) = 0$, the defining relation for $f$ yields
\[
f(\mu(x,y)) = \mu(f(x), y) + \mu(x, f(y)) - \sigma(x,y) = -\sigma(x,y) = -\sum_{j=0}^{0} \mu^{0} \circ \sigma \circ \mu^0(x,y).
\]
For every $i \geq 1$ and every tuple of generators $(z_1, \ldots, z_{i+2}) \in X^{i+2}$, we have
\begin{align*}
&f \circ\mu^{i+1}(z_1, \ldots, z_{i+2})\\
&= f\big( \mu(\mu^i(z_1, \ldots, z_{i+1}), z_{i+2}) \big) \\
&= \mu(f(\mu^i(z_1, \ldots, z_{i+1})), z_{i+2}) + \mu(\mu^i(z_1, \ldots, z_{i+1}), f(z_{i+2})) - \sigma(\mu^i(z_1, \ldots, z_{i+1}), z_{i+2}) \\
&= \mu(f(\mu^i(z_1, \ldots, z_{i+1})), z_{i+2}) - \sigma(\mu^i(z_1, \ldots, z_{i+1}), z_{i+2})\\
&= \mu( -\sum_{j=0}^{i-1} \mu^{i-1-j} \circ \sigma \circ \mu^j(z_1, \ldots, z_{i+1}), z_{i+2} ) - \sigma(\mu^i(z_1, \ldots, z_{i+1}), z_{i+2}) \\
&= -\sum_{j=0}^{i-1} \mu^{i-j} \circ \sigma \circ \mu^j(z_1, \ldots, z_{i+2}) - \mu^0 \circ \sigma \circ \mu^i(z_1, \ldots, z_{i+2}) \\
&= -\sum_{j=0}^{i} \mu^{i-j} \circ \sigma \circ \mu^j(z_1, \ldots, z_{i+2}).
\end{align*}
This completes the induction.

Finally, we show that $f \circ \mu^i = 0$ on tuples of generators for all $i \geq k$. Write $i = k + c$ with $c \geq 0$. Then
\begin{align*}
f \circ \mu^i &= -\sum_{j=0}^{k+c-1} \mu^{k+c-1-j} \circ \sigma \circ \mu^j \\
&= -\sum_{j=0}^{k-1} \mu^{k+c-1-j} \circ \sigma \circ \mu^j \;-\; \sum_{j=k}^{k+c-1} \mu^{k+c-1-j} \circ \sigma \circ \mu^j \\
&= -\mu^c \circ \Big( \sum_{j=0}^{k-1} \mu^{k-1-j} \circ \sigma \circ \mu^j \Big) \;-\; \sum_{j=k}^{k+c-1} \mu^{k+c-1-j} \circ \sigma \circ \mu^j\\
&=0.
\end{align*}

Hence $L_{(k)}(p|q)$ is $k$-rigid.
\end{proof}
\section{Acknowledgement}

\end{document}